\documentclass[12pt,a4paper]{article}
\usepackage[T1]{fontenc}
\usepackage[utf8]{inputenc}
\usepackage{amsmath,amssymb,amsthm}
\usepackage{txfonts}
\usepackage[left=22.5mm,right=22.5mm,top=30mm,bottom=30mm]{geometry}
\usepackage{microtype}
\usepackage[hidelinks]{hyperref}

\newtheorem{theorem}{Theorem}[section]
\newtheorem{lemma}[theorem]{Lemma}
\newtheorem{corollary}[theorem]{Corollary}
\newtheorem{conjecture}[theorem]{Conjecture}
\newtheorem{observation}[theorem]{Observation}
\newtheorem{claim}{Claim}
\newenvironment{claimproof}[1][Proof]%
  {\begin{proof}[#1]}%
  {\end{proof}}

\hypersetup{
  pdftitle={Paths and cycles through independent sets and their neighbours},
  pdfsubject={Cycles, independent sets, connectivity and spanning paths},
  pdfkeywords={Thomassen conjecture, Woodall conjecture, independent set, longest path}
}

\title{Paths and cycles through independent sets\\and their neighbours}
\author{
Zhen Liu\thanks{ Center for Discrete Mathematics, Fuzhou University, Fuzhou, Fujian 350003, China. Email: 1552580575@qq.com}
~~~
Caihong Yang \thanks{ School of Mathematics and Physics, China University of Geosciences, Wuhan, China. Research supported by the Scientific Research Funds at China University of Geosciences (Wuhan) (Project No.~2026039). Email: yangch@cug.edu.cn}
~~~
Qinghou Zeng\thanks{ Center for Discrete Mathematics, Fuzhou University, Fuzhou, Fujian 350003, China. Research supported by National Key R\&D Program of China (Grant No. 2023YFA1010202) and National Natural Science Foundation of China (Grant No. 12371342).
Email: zengqh@fzu.edu.cn}
}

\date{}

\begin{document}
\maketitle

\begin{abstract}
More than forty years ago, Thomassen conjectured that every
$k$-connected graph $G$ with independence number $\alpha(G)\ge k\ge 2$
contains a cycle through $k$ independent vertices and all their
neighbours. We prove a stronger form of this conjecture, thereby
settling it in full. Moreover, our method extends to a related
problem on longest paths and settles Woodall's path conjecture:
for $k\ge 1$, if a $k$-connected graph $G$ has no spanning path, then
every longest path $P$ satisfies
$\alpha(G-V(P))\le\alpha(G)-k-1$.
\end{abstract}

\begingroup\small
\par\endgroup

\section{Introduction}

All graphs considered in this paper are finite, undirected and simple.
For a graph $G$, let $V(G)$ and $E(G)$ denote its vertex set and edge
set, respectively. A set of vertices is \emph{independent} if no two of
its vertices are adjacent. The \emph{independence number} $\alpha(G)$
is the maximum size of an independent set in $G$; the graph with no
vertices has independence number zero. A graph is \emph{$k$-connected}
if it has at least $k+1$ vertices and remains connected after the
deletion of fewer than $k$ vertices. A \emph{spanning path} contains
every vertex of the graph, and a graph is \emph{Hamiltonian} if it has
a \emph{Hamilton cycle}, that is, a cycle through all its vertices. A
longest path or cycle has the maximum number of vertices among all
paths or cycles, respectively.

For $X\subseteq V(G)$, let $G[X]$ be the subgraph induced by $X$,
write $G-X=G[V(G)\setminus X]$, and define
\[
  N_G(X)=\{v\in V(G)\setminus X:v\text{ has a neighbour in }X\},
  \qquad N_G[X]=X\cup N_G(X).
\]
These are the \emph{external neighbourhood} and \emph{closed
neighbourhood} of $X$, respectively.

A classical theorem of Chv\'atal and Erd\H{o}s~\cite{ChvatalErdos}
states that every $k$-connected graph $G$ on at least three vertices
with $\alpha(G)\le k$ is Hamiltonian; for $\alpha(G)\ge k\ge 2$,
O, West and Wu~\cite{OWestWu} confirmed a conjecture of Fouquet and
Jolivet~\cite{FouquetJolivet} that $G$ contains a cycle of order at
least $k\bigl(|V(G)|+\alpha(G)-k\bigr)/\alpha(G)$.
Thomassen proposed the following related conjecture.

\begin{conjecture}[Thomassen~\cite{Fournier1985,JacksonOrdaz}]
\label{conj:thomassen}
Let $G$ be a $k$-connected graph with $\alpha(G)\ge k\ge 2$.
Then there exist an independent set $S$ of size $k$ and a cycle $C$
such that $N_G[S]\subseteq V(C)$.
\end{conjecture}

Kouider~\cite{Kouider} proved that every $k$-connected graph $G$ with
$\alpha(G)\ge k\ge 2$ contains a cycle $C$ with
$\alpha(G-V(C))\le\alpha(G)-k$; this bound follows from
Conjecture~\ref{conj:thomassen} by adjoining $S$ to a maximum
independent set of $G-V(C)$ (see also Ma, Ning and
Zhao~\cite{MaNingZhao} for recent structural results on $G-V(C)$ in
$k$-connected graphs).
Conjecture~\ref{conj:thomassen} was previously confirmed for $k=2$ by
Thomassen~\cite{Fournier1985}, for $k=3$ by
Manoussakis~\cite{Manoussakis1985}, and when $\alpha(G)\le k+3$ or
$G-V(C)$ has at most three components for a longest cycle $C$
(see Li~\cite{Li}).
Ozeki~\cite{OzekiThesis} also verified it whenever a longest path has
at most two more vertices than a longest cycle.
In particular, Ozeki, Tsugaki and
Yamashita~\cite{OzekiTsugakiYamashita} established it for $k\ge 3$
when every four independent vertices have degree sum at least
$|V(G)|+6$.
In this paper, we settle Conjecture~\ref{conj:thomassen} in full by
proving the following stronger result.

\begin{theorem}\label{thm:main}
Let $G$ be a $k$-connected non-Hamiltonian graph, where $k\ge 2$.
For every longest path $P$ in $G$ and each endvertex $z$ of $P$,
there exist an independent set $S$ of size $k$ and a cycle $C$
such that
$N_G[S]\subseteq V(C)\subseteq V(P)\setminus\{z\}$.
\end{theorem}

Theorem~\ref{thm:main} implies Conjecture~\ref{conj:thomassen}.
Indeed, the non-Hamiltonian case is immediate.
If $G$ is Hamiltonian, then the hypothesis $\alpha(G)\ge k$ provides
an independent set $S$ of size $k$, and any Hamilton cycle $C$
satisfies $N_G[S]\subseteq V(C)$.
Moreover, in Theorem~\ref{thm:main} we have $z\notin N_G[S]$, so
$S\cup\{z\}$ is an independent set of size $k+1$.
Thus every $k$-connected graph with $\alpha(G)\le k$ and $k\ge 2$ is
Hamiltonian; since a graph on at least three vertices with
$\alpha(G)\le 1$ is complete, this recovers the Chv\'atal--Erd\H{o}s
theorem~\cite{ChvatalErdos}.

Our method also extends to a related problem on longest paths.
At the 1989 British Combinatorial Conference~\cite{Cameron}, Woodall
conjectured that for $k\ge 1$, in every $k$-connected graph $G$ with no
spanning path, every longest path $P$ satisfies
$\alpha(G-V(P))\le\alpha(G)-k-1$.
This conjecture was previously known for $k\le 2$~\cite{Cameron} and
for $\alpha(G)=k+2$~\cite{RaoLi};
by adding a new vertex adjacent to every vertex of $G$ so that $P$
extends to a longest cycle, the results of Li~\cite{Li} also imply
it when $\alpha(G)\in\{k+3,k+4\}$ or $G-V(P)$ has at most three
components.

In a study of Thomassen's chord conjecture, Zhan~\cite{Zhan} recorded
Chen's observation that in a graph of minimum degree at least $k\ge 2$,
every longest path $P$ contains at least $k+1$ vertices whose neighbours
all lie on $P$.
For $k$-connected non-Hamiltonian graphs, we obtain the following
corollary of Theorem~\ref{thm:main}, which shows that such $k+1$
vertices can be chosen to form an independent set containing any given
endvertex of $P$.

\begin{corollary}\label{cor:path}
Let $G$ be a $k$-connected non-Hamiltonian graph, where $k\ge 2$.
For every longest path $P$ in $G$ and each endvertex $r$ of $P$,
there exists an independent set $S$ of size $k+1$ such that
$r\in S$ and $N_G[S]\subseteq V(P)$.
\end{corollary}

Together with an elementary argument for $k=1$,
Corollary~\ref{cor:path} settles Woodall's path conjecture.

\begin{corollary}[Woodall's path conjecture]\label{cor:woodall}
Let $G$ be a $k$-connected graph with no spanning path, where
$k\ge 1$. Then every longest path $P$ in $G$ satisfies
$\alpha(G-V(P))\le\alpha(G)-k-1$.
\end{corollary}

The rest of the paper is organized as follows.
In Section~\ref{sec:endpoints} we establish our key lemma on
spanning-path endvertices together with an elementary observation on
longest paths.
In Section~\ref{sec:mainproof} we prove Theorem~\ref{thm:main} and
deduce Corollaries~\ref{cor:path} and~\ref{cor:woodall}.

\begin{samepage}
\medskip
\noindent\textbf{Notation.}
For $v\in V(G)$, write $N_G(v)=N_G(\{v\})$, $N_G[v]=N_G[\{v\}]$ and
$d_G(v)=|N_G(v)|$. The order of a path or cycle is its number of
vertices. Single-vertex paths are allowed. A path is written as
$(v_1,\ldots,v_p)$ in its order of traversal, with endvertices $v_1$
and $v_p$.
If $x$ and $y$ are vertices of a path $Q$, then $Q[x,y]$ denotes the
subpath from $x$ to $y$, including both ends and traversed in that
direction; in particular, $Q[x,x]$ is the single-vertex path. When
pairwise vertex-disjoint subpaths are listed in order, they are
joined by the specified edges between consecutive subpaths.
\par
\end{samepage}

\section{Preliminary results}\label{sec:endpoints}

In this section we establish a key lemma on the endvertices of
spanning paths and record a standard elementary observation on
longest paths that will be used in Section~\ref{sec:mainproof}.

\begin{lemma}\label{lem:endpoints}
Let $H$ be a graph on at least two vertices, and let $r\in V(H)$
be an endvertex of a spanning path of $H$.
Let $V_1$ be the set of vertices $v$ such that $H$ has a spanning
path with endvertices $r$ and $v$.
Then there exists a nonempty set $X\subseteq V_1$ such that
$|N_H(X)|\le\alpha(H[V_1])$.
\end{lemma}

\begin{proof}
We proceed by induction on $|V(H)|$.
Since $|V(H)|\ge 2$ and $r$ is an endvertex of a spanning path of $H$,
we have $\varnothing\ne V_1\subseteq V(H)\setminus\{r\}$.
If $V_1=V(H)\setminus\{r\}$, then taking $X=V_1$ gives
$N_H(X)\subseteq\{r\}$, so $|N_H(X)|\le 1\le\alpha(H[V_1])$; in
particular, this covers the base case $|V(H)|=2$.
Hence we may assume that $V(H)\setminus(V_1\cup\{r\})\ne\varnothing$
and that the lemma holds for graphs with fewer vertices.

Since $V(H)\setminus(V_1\cup\{r\})\ne\varnothing$, every spanning path
of $H$ starting at $r$ contains a vertex outside $V_1$ after $r$,
while its final vertex belongs to $V_1$.
Hence its last vertex outside $V_1$ is distinct from $r$ and is
followed by at least one vertex.
Choose a spanning path $P=(y_1,\ldots,y_\ell,v_1,\ldots,v_m)$ of $H$
with $y_1=r$, $y_\ell\notin V_1$ and $\{v_1,\ldots,v_m\}\subseteq V_1$
minimizing $m$.
Then $\ell\ge 2$ and $m\ge 1$.

Put $H'=H[\{y_\ell,v_1,\ldots,v_m\}]$.
Since $\ell\ge 2$ and $m\ge 1$, we have $r=y_1\notin V(H')$ and $2\le |V(H')|<|V(H)|$.
Let $V_2$ be the set of vertices $v$ such that $H'$ has a spanning
path with endvertices $y_\ell$ and $v$; since $(y_\ell,v_1,\ldots,v_m)$
spans $H'$, we have
$\varnothing\ne V_2\subseteq\{v_1,\ldots,v_m\}\subseteq V_1$.
By induction applied to $H'$ and $y_\ell$, there exists a nonempty set
$X'\subseteq V_2$ with $|N_{H'}(X')|\le\alpha(H'[V_2])$.
Set $A=N_H(X')\setminus V(H')$; then
$A\subseteq V(H)\setminus V(H')=\{y_1,\ldots,y_{\ell-1}\}$.
For each $a=y_i\in A$, define its successor on $P$ by
$a^+=y_{i+1}\in V(P[r,y_\ell])$, and put $A^+=\{a^+:a\in A\}$.

\begin{claim}\label{clm:subset}
$A^+\subseteq V_1\setminus V(H')$.
\end{claim}

\begin{claimproof}
Fix $a\in A$. Since $A\subseteq N_H(X')$, choose $x\in N_H(a)\cap X'$.
As $X'\subseteq V_2$, there is a spanning path
$T=(y_\ell,u_1,\ldots,u_m)$ of $H'$ with $u_m=x$; hence
$au_m\in E(H)$ and $\{u_1,\ldots,u_m\}=\{v_1,\ldots,v_m\}$.
Joining
\[
  P[r,a],\quad T[u_m,u_1],\quad P[y_\ell,a^+]
\]
in this order by the edges $au_m$ and $u_1y_\ell$ yields a spanning
path of $H$ from $r$ to $a^+$.
Thus $a^+\in V_1$.
Since $a^+\in V(P[r,y_\ell])$ and $y_\ell\notin V_1$, we have
$a^+\in\{y_1,\ldots,y_{\ell-1}\}=V(H)\setminus V(H')$.
As $a\in A$ was arbitrary, $A^+\subseteq V_1\setminus V(H')$.
\end{claimproof}

\begin{claim}\label{clm:noedge}
No edge joins $A^+$ to $V_2$.
\end{claim}

\begin{claimproof}
Suppose to the contrary that $N_H(a^+)\cap V_2\ne\varnothing$ for some
$a\in A$. As in the proof of Claim~\ref{clm:subset}, there is a
spanning path $T=(y_\ell,u_1,\ldots,u_m)$ of $H'$ with $au_m\in E(H)$.
Since $V_2\subseteq\{v_1,\ldots,v_m\}=\{u_1,\ldots,u_m\}$, we have
$a^+u_j\in E(H)$ for some $1\le j\le m$.
Joining
\[
  P[r,a],\quad T[u_m,u_j],\quad P[a^+,y_\ell],\quad T[u_1,u_{j-1}]
\]
in this order by the edges $au_m$, $u_ja^+$ and $y_\ell u_1$, omitting
$T[u_1,u_{j-1}]$ and $y_\ell u_1$ if $j=1$, yields a spanning path
$P'$ of $H$ starting at $r$.
If $j=1$, then $P'$ ends at $y_\ell$, contradicting $y_\ell\notin V_1$.
If $j>1$, then $P'=(r,\ldots,y_\ell,u_1,\ldots,u_{j-1})$ satisfies
$y_\ell\notin V_1$ and
$\{u_1,\ldots,u_{j-1}\}\subseteq\{v_1,\ldots,v_m\}\subseteq V_1$;
since $j-1<m$, this contradicts the minimality of $m$ in the choice of $P$.
\end{claimproof}

\begin{claim}\label{clm:indep}
The set $A^+$ is independent.
\end{claim}

\begin{claimproof}
Suppose to the contrary that $a^+b^+\in E(H)$ for distinct $a,b\in A$.
Since $A\subseteq\{y_1,\ldots,y_{\ell-1}\}$, we may assume without loss
of generality that $a$ precedes $b$ on $P[r,y_\ell]$.
As in the proof of Claim~\ref{clm:subset}, there is a spanning path
$T=(y_\ell,u_1,\ldots,u_m)$ of $H'$ with $au_m\in E(H)$.
Since $b\in A\subseteq N_H(X')$ and
$X'\subseteq V_2\subseteq\{v_1,\ldots,v_m\}=\{u_1,\ldots,u_m\}$,
we have $bu_j\in E(H)$ for some $1\le j\le m$.
Joining
\[
  P[r,a],\quad T[u_m,u_j],\quad P[b,a^+],\quad
  P[b^+,y_\ell],\quad T[u_1,u_{j-1}]
\]
in this order by the edges $au_m$, $u_jb$, $a^+b^+$ and $y_\ell u_1$,
omitting $T[u_1,u_{j-1}]$ and $y_\ell u_1$ if $j=1$, yields a spanning
path $P'$ of $H$ starting at $r$.
If $j=1$, then $P'$ ends at $y_\ell$, contradicting $y_\ell\notin V_1$.
If $j>1$, then $P'=(r,\ldots,y_\ell,u_1,\ldots,u_{j-1})$, which as in
the proof of Claim~\ref{clm:noedge} contradicts the minimality of $m$
in the choice of $P$.
\end{claimproof}

Let $I$ be a maximum independent set of $H'[V_2]=H[V_2]$.
Since $I\subseteq V_2\subseteq V(H')\cap V_1$, we have
$A^+\cap I=\varnothing$ by Claim~\ref{clm:subset}, and $A^+\cup I$ is
independent in $H$ by Claims~\ref{clm:noedge} and~\ref{clm:indep}.
Moreover, since $H'$ is induced and $X'\subseteq V(H')$, we have
$N_H(X')=A\cup N_{H'}(X')$ with $A\cap N_{H'}(X')=\varnothing$.
As $|A^+|=|A|$ by definition, we obtain
\[
  |N_H(X')|
  =|A|+|N_{H'}(X')|
  \le |A|+\alpha(H'[V_2])
  =|A^+|+|I|
  =|A^+\cup I|
  \le\alpha(H[V_1]),
\]
where the first inequality follows from the induction hypothesis, and
the second holds because the independent set $A^+\cup I$ is contained
in $V_1$ by Claim~\ref{clm:subset} and $I\subseteq V_1$.
Taking $X=X'$ completes the induction, since
$\varnothing\ne X'\subseteq V_2\subseteq V_1$.
\end{proof}

The bound in Lemma~\ref{lem:endpoints} is sharp.
Let $H=K_{s,s}$ with $s\ge 1$, bipartition $(A,B)$ and $r\in A$.
Every spanning path starting at $r$ alternates between $A$ and $B$
and thus ends in $B$; since $H$ is complete bipartite, we have
$V_1=B$.
Consequently, every nonempty $X\subseteq V_1$ satisfies $N_H(X)=A$,
so $|N_H(X)|=s=\alpha(H[V_1])$.

\begin{observation}\label{obs:no-cycle}
Let $G$ be a connected non-Hamiltonian graph, and let $P$ be a
longest path in $G$. Then no cycle in $G$ has vertex set $V(P)$.
\end{observation}

\begin{proof}
Suppose to the contrary that $G$ contains a cycle $C$ with $V(C)=V(P)$.
Since $G$ is non-Hamiltonian, $V(G)\setminus V(C)\ne\varnothing$.
By the connectedness of $G$, some vertex in $V(G)\setminus V(C)$ has a
neighbour on $C$, yielding a path in $G$ of order $|V(P)|+1$, a
contradiction.
\end{proof}

\section{Proofs of the main results}\label{sec:mainproof}

In this section we prove Theorem~\ref{thm:main}, thereby settling
Thomassen's conjecture (Conjecture~\ref{conj:thomassen}), and then
deduce Corollaries~\ref{cor:path} and~\ref{cor:woodall}.

\begin{proof}[Proof of Theorem~\ref{thm:main}]
Write $P=(v_1,\ldots,v_p)$ with $v_1=z$.
Since $G$ is $k$-connected with $k\ge 2$, it is connected and
$d_G(v_p)\ge k\ge 2$.
As $P$ is a longest path in $G$, we have
$N_G(v_p)\subseteq V(P)\setminus\{v_p\}$, so $p\ge d_G(v_p)+1\ge 3$
and $v_p$ has a neighbour $v_i$ with $1\le i\le p-2$.
If $i=1$, then $P$ together with $v_pv_1$ would form a cycle in $G$
with vertex set $V(P)$, contradicting Observation~\ref{obs:no-cycle}.
Hence $2\le i\le p-2$.
Then $P[v_i,v_p]$ together with $v_pv_i$ forms a cycle disjoint from
the nonempty path $P[v_1,v_{i-1}]$, and $v_{i-1}v_i\in E(G)$.

It follows that there exist a cycle $C$, a nonempty path
$T=(t_1,\ldots,t_h)$ with $t_1=z$, and a vertex $a\in V(C)$ such that
\[
  V(C)\cap V(T)=\varnothing,\qquad
  V(C)\cup V(T)=V(P),\qquad t_ha\in E(G).
\]
Choose such $C$, $T$ and $a$ maximizing $|V(C)|$.

Set $H=G[V(C)]$. Since $C$ is a cycle containing $a$, we have
$|V(H)|=|V(C)|\ge 3$ and $a$ is an endvertex of a spanning path
of $H$. Let $V_1$ be the set of vertices $v$ such that $H$ has a
spanning path with endvertices $a$ and $v$. We claim that
\begin{equation}\label{eq:closed}
  N_G[V_1]\subseteq V(C).
\end{equation}
Fix $v\in V_1$, and choose a spanning path $R$ of $H$ from $a$ to $v$.
Since $V(T)\cap V(C)=\varnothing$ and $t_ha\in E(G)$, joining $T$
and $R$ by $t_ha$ yields a path $Q$ in $G$ with vertex set
$V(T)\cup V(C)=V(P)$ and endvertex $v$.
Since $P$ is a longest path in $G$ and $|V(Q)|=|V(P)|$, the path $Q$
is also a longest path in $G$, so $N_G(v)\subseteq V(P)$.

Suppose to the contrary that $vt_j\in E(G)$ for some $1\le j\le h$.
Then $Q[t_j,v]$ together with $vt_j$ forms a cycle $C'$ with
$V(C')=V(C)\cup\{t_j,\ldots,t_h\}$, so $|V(C')|>|V(C)|$.
If $j=1$, then $V(C')=V(P)$, contradicting
Observation~\ref{obs:no-cycle}; if $j>1$, then $C'$, the nonempty path
$T[t_1,t_{j-1}]$ and $t_j\in V(C')$ contradict the maximality of
$|V(C)|$.
Hence $N_G(v)\cap V(T)=\varnothing$.
Together with $v\in V(C)$ and $N_G(v)\subseteq V(P)=V(C)\cup V(T)$,
this gives $N_G[v]\subseteq V(C)$, proving~\eqref{eq:closed}.

By Lemma~\ref{lem:endpoints} applied to $H$ and $a$, there exists a
nonempty set $X\subseteq V_1$ with $|N_H(X)|\le\alpha(H[V_1])$.
Since $X\subseteq V_1$ and $H=G[V(C)]$, it follows from~\eqref{eq:closed}
that $N_G[X]\subseteq V(C)$ and $N_G(X)=N_H(X)$.
Moreover, $V(C)=V(P)\setminus V(T)\subseteq V(P)\setminus\{z\}$ as
$z=t_1\in V(T)$, so $z\notin N_G[X]$ and $N_G(X)$ separates the nonempty
set $X$ from $z$ in $G$.
By the $k$-connectivity of $G$,
\[
  k\le |N_G(X)|=|N_H(X)|\le\alpha(H[V_1])=\alpha(G[V_1]).
\]
Hence $G$ has an independent set $S\subseteq V_1$ of size $k$,
and~\eqref{eq:closed} yields
$N_G[S]\subseteq V(C)\subseteq V(P)\setminus\{z\}$.
\end{proof}

For $k\ge 2$, the $k$-connected non-Hamiltonian graph $G=K_{k,k+1}$
shows that in Theorem~\ref{thm:main} and Conjecture~\ref{conj:thomassen}
the size $k$ cannot be increased and $S$ cannot be prescribed.
Indeed, if $(A,B)$ is the bipartition of $G$ with $|A|=k$ and $|B|=k+1$,
then every cycle $C$ satisfies $|V(C)\cap B|=|V(C)\cap A|\le k$, so
$B\not\subseteq V(C)$.
Since every vertex of $A$ has neighbourhood $B$, any set $S$ with
$N_G[S]\subseteq V(C)$ satisfies $S\subseteq V(C)\cap B$, giving
$|S|\le k$ and $S\ne A$.

\begin{proof}[Proof of Corollary~\ref{cor:path}]
By Theorem~\ref{thm:main} with $z=r$, there exists an independent set
$S_0$ of size $k$ such that $N_G[S_0]\subseteq V(P)\setminus\{r\}$.
Then $S=S_0\cup\{r\}$ is an independent set of size $k+1$ since
$r\notin N_G[S_0]$.
Moreover, $N_G[r]\subseteq V(P)$ as $r$ is an endvertex of the longest
path $P$, so $N_G[S]=N_G[S_0]\cup N_G[r]\subseteq V(P)$.
\end{proof}

\begin{proof}[Proof of Corollary~\ref{cor:woodall}]
Let $P$ be a longest path in $G$. Since $G$ has no spanning path, $G$ is
non-Hamiltonian. We first find an independent set $S$ of size $k+1$ with
$N_G[S]\subseteq V(P)$.

If $k\ge 2$, such a set $S$ exists by Corollary~\ref{cor:path}.
If $k=1$, then $|V(G)|\ge 3$ as $G$ is connected and has no spanning
path, so $|V(P)|\ge 3$.
Let $S$ consist of the two endvertices of $P$; then $|S|=2$,
$N_G[S]\subseteq V(P)$ by the maximality of $P$, and $S$ is independent
since an edge between its vertices would close $P$ to a cycle with
vertex set $V(P)$, contradicting Observation~\ref{obs:no-cycle}.

In either case, let $I$ be a maximum independent set of $G-V(P)$.
Since $N_G[S]\subseteq V(P)$, we have $I\cap N_G[S]=\varnothing$, so
$S\cup I$ is an independent set in $G$ of size $k+1+\alpha(G-V(P))$.
Therefore $k+1+\alpha(G-V(P))\le\alpha(G)$, giving
$\alpha(G-V(P))\le\alpha(G)-k-1$.
\end{proof}

The bound in Corollary~\ref{cor:woodall} is sharp for every $k\ge 1$.
For $t\ge 2$, let $G=K_{k,k+t}$ have bipartition $(A,B)$ with $|A|=k$
and $|B|=k+t$. Then $G$ is $k$-connected and $\alpha(G)=k+t$.
Every longest path $P$ in $G$ uses all $k$ vertices of $A$ and $k+1$
vertices of $B$, leaving $t-1\ge 1$ vertices of the independent set $B$
outside $V(P)$.
Hence $G$ has no spanning path and $\alpha(G-V(P))=t-1=\alpha(G)-k-1$.

\section*{Declaration on the use of generative AI}
AI tools were used to assist in discussing proof strategies, checking proofs, and polishing the exposition of this paper. The authors have carefully reviewed all outputs from these tools and take full responsibility for the mathematical content of the manuscript.

\end{document}